\documentclass[a4paper,oneside]{amsart}
\usepackage{amssymb}
\usepackage{mathtools}
\usepackage{enumerate}
\usepackage{mathrsfs}
\usepackage{booktabs}
\newtheorem{thm}{Theorem}[section]
\newtheorem{coro}[thm]{Corollary}
\newtheorem{prop}[thm]{Proposition}

\newtheorem{lem}[thm]{Lemma}
\newtheorem*{claim}{Claim}
\theoremstyle{definition}
\newtheorem{defn}[thm]{Definition}

\newtheorem{question}[thm]{Question}
\newcommand{\Rset}{\mathbb{R}}
\newcommand{\Nset}{\omega}
\newcommand{\Cset}{2^\omega}
\newcommand{\CCset}{2^\omega_\bullet}
\newcommand{\cset}{2^{<\omega}}
\newcommand{\ccset}{2^{<\omega}_\bullet}
\newcommand{\Pset}{\omega^\omega}
\newcommand{\pset}{\omega^{<\omega}}
\newcommand{\abs}[1]{\lvert#1\rvert}
\newcommand{\aabs}[1]{\Big\lvert#1\Big\rvert}
\newcommand{\Abs}[1]{\lVert#1\rVert}
\newcommand{\eps}{\varepsilon}
\newcommand{\del}{\delta}
\newcommand{\Del}{\Delta}
\newcommand{\xxx}{\mathsf{X}}

\newcommand{\zzz}{\mathsf{Z}}
\newcommand{\yyy}{\mathsf{Y}}
\newcommand{\si}{$\sigma$-}
\newcommand{\uarrow}[1]{\underrightarrow{#1\vspace{-0.23ex}}}

\newcommand{\pack}{\mathscr{P}}
\newcommand{\lpack}{\underline{\pack}}
\newcommand{\hsm}{\boldsymbol\nu}
\newcommand{\lhs}{\underline{\hsm}}
\newcommand{\uhs}{\overline{\hsm}}
\newcommand{\dhs}{\uarrow{\hsm}\hspace{-0.4ex}}
\newcommand{\lhsp}{\underline{\hsm}^\phi}
\DeclareMathOperator{\diam}{diam}
\DeclareMathOperator{\spt}{spt}
\DeclareMathOperator{\dom}{dom}

\DeclareMathOperator{\ldens}{\underline{dens}}
\newcommand{\clos}[1]{\overline{#1}}
\newcommand{\upto}{{\nearrow}}
\newcommand{\subs}{\subseteq}
\renewcommand{\leq}{\leqslant}
\renewcommand{\geq}{\geqslant}
\newcommand{\seq}[1]{\langle#1\rangle}
\newcommand{\rest}{{\restriction}}
\newcommand{\concat}{\mkern-1mu^\smallfrown\mkern-2mu}
\newcommand{\cyl}[1]{\langle #1\rangle}

\newcommand{\fmany}{\forall^\infty}
\newcommand{\FF}{\mathcal{F}}
\newcommand{\AAA}{\mathcal{A}}
\newcommand{\embed}{\zeta}
\newenvironment{enum}{\begin{enumerate}[\rm(i)]}{\end{enumerate}}
\newenvironment{enuma}{\begin{enumerate}[\rm(a)]}{\end{enumerate}}
\newenvironment{itemyze}%
  {\begin{list}{\textbullet}{\labelwidth1ex\setlength{\leftmargin}{1.5em}}}%
  {\end{list}}
\newenvironment{cproof}{\noindent$\boldsymbol\vdash$}{\renewcommand{\qedsymbol}%
  {$\boldsymbol\dashv$}\hfill\qed\par}
\begin{document}
\title
{Packing and Hewitt-Stromberg measures}

\author{Michael Hru{\v s}{\'a}k}
\address{Michael Hru{\v s}{\'a}k. Centro de Ciencias Matem\'aticas, UNAM, 
Apartado Postal 61-3, Xangari, 58089, Morelia, Michoac\'an, M\'exico.}
\author{Ond\v rej Zindulka}
\address
{Ond\v rej Zindulka, Department of Mathematics\\
Faculty of Civil Engineering\\
Czech Technical University\\
Th\'akurova 7\\
160 00 Prague 6;
University of New York in Prague,
Lond\'ynsk\'a 41, 120 00 Prague
Czech Republic}
\email{ondrej.zindulka@cvut.cz,ozindulka@unyp.cz}
\thanks{The authors gratefully acknowledges support received from a DGAPA-PAPIIT grant IN107526 and a SECIHTI grant CBF-2025-I-898.
}

\begin{abstract}
We prove that Hewitt-Stromberg measures are inner regular but not semifinite;
box-counting submeasures are semifinite,
but in most cases are far from being a measure; and that lower packing measures
are neither inner regular nor semifinite.
\end{abstract}

\maketitle

\section{Introduction}

Hausdorff measure, introduced in 1918 by Hausdorff, is arguably by far 
the most important fractal measure. 
As a complement/dual notion to the Hausdorff measure, 
Tricot introduced packing measure in 1982.
Both Hausdorff and packing measures are typically non-\si finite,
but on an analytic set and with a reasonable defining gauge
they enjoy two regularity properties of major importance: 
\begin{itemyze}
\item Inner regularity: every Borel set of positive measure contains 
a compact set of positive measure,
\item Semifiniteness: every Borel set 
of infinite measure contains a Borel set of finite positive measure.
\end{itemyze}
Note that Hausdorff measures are not, in general, semifinite, 
as proved by a beautiful example~\cite{MR240267} by Davies and Rogers,
and that analycity of the underlying space is necessary,
as proved in~\cite{MR2957686}.
Semifiniteness of Hausdorff measures induced by doubling gauges was decided 
only in 1995  by Howroyd's theorem~\cite{MR1317515} that roofs 
earlier results of Besicovitch~\cite{MR0048540} and Davies~\cite{MR0053184}:
Hausdorff measure on an analytic space induced by a doubling gauge is both semifinite and inner regular.
As for packing measures, Joyce and Preiss~\cite{MR1346667} proved that
packing measure on an analytic space is both semifinite and inner regular.

In this paper, we are concerned with three cousins of the packing measure:
Hewitt-Stromberg, box-counting and lower packing measures.
\begin{itemyze}
\item 
\emph{Hewitt-Stromberg measure} was introduced by 
Hewitt and Stromberg~\cite[(10.51)]{MR0188387} in 1965.
It is related to the lower packing dimension.
\item 
\emph{Box-counting submeasure} was introduced by Gerard A.~Edgar in his 1998 
book~\cite[1.4.8]{MR1484412}. He claims, without a proof, that it is a metric outer
measure. We will show here that it is, in fact, not a measure (see e.g Corollary \ref{euclid3}). This observation affects to various degree results in several published articles, including \cite{MR4563067,MR4349456,MR4445921,MR3831258,MR4128263,MR3114775}.
\item 
\emph{Lower packing measure} was introduced by O.~Zindulka~\cite{MR3114775} in 2012.
\end{itemyze}
All of them are tightly connected to the basic types of fractal dimension. Just like the packing measure, all of them are, roughly speaking, based on counting 
non-overlapping balls that fit into the set. 
All of them also use Munroe's \emph{Method I}.
Their definitions are provided in Section~\ref{sec:measures}.

While the Hausdorff and packing measures were proven to be semifinite and inner regular 
30 years ago, it is not yet known whether this holds for these three measures.
The goal of this paper to decide five of the six questions.
We also show what we suspected: in contrast with what Edgar says, the box-counting ``measure''
is almost never a measure.
\medskip

In Section~\ref{sec:measures} we set up notation and recall relevant material, 
including the definitions of the measures in question and other related set functions.

In Section~\ref{sec:box-counting} we prove that the box-counting submeasure 
is very rarely a measure. As a matter of fact, if it is a measure, then it is \si finite.
On the other hand, it is always semifinite. 
These properties are subject to Theorem~\ref{main3} which itself
follows from the main Theorem~\ref{upper1} of the section.

The main Theorem~\ref{lhsir} of Section~\ref{sec:LHS} asserts that 
the Hewitt-Stromberg measure on an analytic space induced by a continuous gauge 
is inner regular. 

In Section~\ref{sec:packing} we construct a compact set in $\Rset^n$ that 
exhibits that if $0<s<n$, then the $s$-dimensional lower packing measure on $\Rset^n$
is neither semifinite nor inner regular. The main theorem of the section is 
Theorem~\ref{mainnn}.

The last Section~\ref{sec:LHS2} analyzes further the compact set of 
Section~\ref{sec:packing}. It follows that the set also exhibits that 
if $0<s<n$, then the $s$-dimensional Hewitt-Stromberg measure on $\Rset^n$,
while inner regular, is not semifinite.

The following table summarizes the results of the paper 
for $s$-dimensional (sub)mea\-sures in Euclidean spaces. 
Note that some of the answers hold in a wider scope.

\medskip
\begin{center}
\renewcommand{\arraystretch}{1.3}
    \begin{tabular}{lccc}
  \toprule
\multicolumn{4}{c}{$s$-dimensional measures in $\Rset^n$, $0<s<1$}\\
  \midrule
               & semifinite & inner regular & measure \\
  \midrule
    Lower packing    & $\times$   &   $\times$   & $\checkmark$       \\
    Hewitt-Stromberg & $\times$   & $\checkmark$ & $\checkmark$     \\
    Box-counting     & $\checkmark$  & \textbf{?}   & $\times$ \\
  \bottomrule
    \end{tabular}
\end{center}

\section{Measures}\label{sec:measures}
We will work in separable metric spaces. 
All spaces under consideration are supposed to be analytic.
We use $d$ as a generic symbol for a metric.
The diameter of a set $A\subs X$ is denoted by $\diam A$. 
The closed ball of radius $r$ centered at $x$ is denoted by $B(x,r)$ and
$B(F,r)=\bigcup_{x\in F} B(x,r)$. If there are more metrics in the same context, 
we write, e.g., $B_\rho(x,r)$.

$\Rset$ has the usual meaning;  $\Nset$ stands for 
the sets of natural numbers including zero, and 
by $\abs F$ denotes the cardinality of a set $F$.

Recall that a \emph{gauge} is a non-deceasing right-continuous function 
$\phi:[0,\infty)\to[0,\infty)$ such that $\phi(r)=0$ if and only if $r=1$.

\subsection*{Inner regularity and semifiniteness}
A set function $\mu$ on a space $X$ is called \emph{inner regular} (or \emph{tight})
if for every Borel set $B\subs X$ such that $\mu(B)>0$ there is a compact set 
$K\subs B$ such that $\mu(K)>0$. It is well-known that every \si finite 
Borel measure on an analytic space is inner regular.

A set function $\mu$ on a space $X$ is called \emph{semifinite} if 
if every Borel set $B\subs X$ such that $\mu(B)=\infty$ contains a Borel set 
$B'\subs B$ such that $0<\mu(B')<\infty0$.
It is clear that every \si finite Borel measure is semifinite, but not vice versa.
These two properties are of course of major importance.
Whether fractal measures enjoy them 
have been studied since the foundation of fractal geometry.


\subsection*{Packing measures}
Munroe's \emph{Method I}, see~\cite{MR0281862}, 
produces a countably subadditive set function from any monotone set 
function: given a pre-measure $\varsigma$, define
\[
  \widehat\varsigma(E)=\inf\left\{\sum\nolimits_n
  \varsigma(E_n):E\subs\bigcup\nolimits_n E_n\right\}.
\]
If $\varsigma$ is also a metric premeasure, then the resulting $\widehat\varsigma$ 
is \si additive, i.e., a measure. Reference: \cite[2.1]{MR3114775}.

Following G.~A.~Edgar's papers \cite{MR2288081,MR1844397},
we will call an ordered pair $(x,r)\in X\times(0,\infty)$ a \emph{constituent}.
We think of constituents as representing balls $B(x,r)$.
A \emph{packing} is a family of $\pi=\{(x_i,r_i):i\in I\}$ of constituents
such that $d(x_i,x_j)>r_i$ for any distinct $i,j\in I$.
It is a \emph{packing  of a set} $E\subs X$ if
$x_i\in E$ for all $i\in I$.
This notion of packing is taken from~\cite{MR1346667}. It is widely used, e.g.,
in~\cite{MR3114775,MR2288081,MR1844397}.

If $\phi$ is a gauge and $\pi=\{(x_i,r_i):i\in I\}$ a packing, we write
\[
  \phi(\pi)=\sum\{\phi(r_i):i\in I\}.
\]
Given $\del>0$, a packing $\pi$ is called \emph{$\del$-fine}
if $r\leq\del$ for all $(x,r)\in\pi$.
Let $\phi$ be a gauge, $\del>0$ and $E\subs X$. We let
\begin{align*}
  \pack^\phi_\del(E)&=\sup\{\phi(\pi):
    \text{$\pi$ is a $\del$-fine packing of $E$}\}
\shortintertext{and}
   \pack^\phi_0(E)&=\inf_{\del>0}\pack^\phi_\del(E).
\end{align*}
$\pack^\phi_0$ is a content, i.e., a finitely subadditive monotone set function,
but it is not necessarily \si additive.
The \emph{packing measure of $E$ induced by $\phi$}
is defined by $\pack^\phi(E)=\widehat{\pack^\phi_0}(E)$.
If $\phi(r)=r^s$, we write $\pack^{s}$.
This packing measure differs slightly from the original Tricot's definition
that requires packings to consist of balls that are disjoint.
This matter is thoroughly discussed in~\cite{MR1844397}.

We do not deal with packing measure. We are recalling it to emphasize its similarity 
to the fractal measures that we examine.

\subsection*{Lower packing measure}
A set $\Del\subs(0,\infty)$ is called a \emph{scale} if $0$ is a cluster point of $\Del$.
Given a scale $\Del$, a packing $\{(x_i,r_i):i\in I\}$ is
\emph{$\Del$-valued} if $r_i\in\Del$ for each $i\in I$.

Let $\phi$ be a gauge, $\del>0$, $\Del$ a scale and $E\subs X$. We let
\begin{align}\label{lpm0}
  \lpack^{\phi}_0(E)&=
  \inf_\Del\sup\{\phi(\pi):\text{$\pi$ is a $\Del$-valued packing of $E$}\},\\
\intertext{the infimum over all scales; or, equivalently,}
  \lpack^{\phi}_0(E)&=
  \inf\{\pack^{\psi}_0(E):\varlimsup_{r\to0} \psi(r)/\phi(r)\geq1\}. \notag
\end{align}
%
%
The \emph{lower packing measure of $E$ induced by $\phi$}
is defined by $\lpack^{\phi}(E)=\widehat{\lpack^{\phi}_0}(E)$.
While $\lpack^{\phi}_0$ does not have to be even finitely subadditive,
the resulting lower packing measure is, just like the packing measure,
a Borel measure, see~\cite[2.9]{MR3114775}.

The lower packing measure naturally induces the lower packing dimension.
It has been introduced, studied in detail and applied in~\cite{MR3114775} 
that deals with packing measures on cartesian products. It is instrumental 
in the solution of a problem of Hu and Taylor~\cite{MR1269937}.

\subsection*{Hewitt-Stromberg measure}
Given $\del>0$, a set $F\subs X$ \emph{$\del$-separated}
if $\inf\{d(x,y):x,y\in F,\ x\neq y\}>\del$. Recall that $\abs F$ denotes the cardinality
of the set $F$.
For $E\subs X$ and $\del>0$ denote
\begin{equation}\label{eq:capacity0}
  C_\del(E)=\sup\{\abs F:F\subs E, \text{$F$ is $\del$-discrete}\}
\end{equation}
the \emph{$\del$-capacity} of $E$.
The following natural notion appeared first in~\cite[(10.51)]{MR0188387}.
It was named and investigated in~\cite{MR827889,MR918685}.
Other references are~\cite{MR1484412,MR3114775}.
Let $\phi$ be a gauge and $E\subs X$. Let
\begin{equation}\label{capac2}
  \lhs^{\phi}_0(E)=\liminf_{\del\to0}C_\del(E)\phi(\del).
\end{equation}
The \emph{Hewitt-Stromberg measure of $E$ induced by $\phi$} is defined by
$\lhs^{\phi}(E)=\widehat{\lhs^{\phi}_0}(E)$.

The set function $\lhs^{\phi}_0$ has similar properties as $\lpack^{\phi}_0$. In particular,
it does not have to be even finitely subadditive.
The measure $\lhs^{\phi}$ is a Borel-regular outer measure.

A packing $\pi$ is \emph{uniform} if $r=s$ for all $(x,r),(y,s)\in\pi$.
The following trivial fact shows why $\lhs^{\phi}_0$ and $\lpack^{\phi}_0$ are that similar,
cf.~\eqref{lpm0}:
\begin{equation}\label{eq:unif}
  \lhs^{\phi}_0(E)=
  \inf_\Del\sup\{\phi(\pi):\text{$\pi$ is a $\Del$-valued uniform packing of $E$}\}.
\end{equation}
This and~\eqref{lpm0} yields $\lhs^{\phi}_0(E)\leq\lpack^{\phi}_0(E)$ for all $E$ and $\phi$.
It turns out that the two set functions are even more alike:
\begin{prop}[{\cite[2.11]{MR3114775}}]\label{00}
For any set $E\subs X$,
$\lpack^{\phi}_0(E)=0$ if and only if $\lhs^{\phi}_0(E)=0$.
\end{prop}
%
However, $\lhs^{\phi}_0(E)<\infty\Rightarrow\lpack^{\phi}_0(E)<\infty$ fails,
see Section~\ref{sec:packing}.

\subsection*{Box-counting}
We will also consider the upper counterpart of $\lhs^{\phi}_0$. Define
\begin{equation*}
  \uhs^\phi_0(E)=\limsup_{\del\to0}C_\del(E)\phi(\del),\quad
  \uhs^\phi(E)=\widehat{\uhs^\phi_0}(E).
\end{equation*}
It can be also defined in terms of uniform packings, just like in~\eqref{eq:unif}.
%

The notions of $\uhs^\phi_0$ and $\uhs^\phi$ are very natural. 
They appears, implicitly or explicitly, in many papers and books,
Gerard A.~Edgar, in his influential book~\cite[1.4.8]{MR1484412},
says: \emph{%
Next, we replace ``$\liminf$'' by ``$\limsup$'' in the definitions.%
[\dots]%
Then apply Method I to obtain an outer measure. It is a metric outer
measure.}
Various papers, including~\cite{MR3114775}, 
took the statement for granted. However,
while $\uhs^\phi(E)$ is a \emph{submeasure}, i.e., a \si subadditive set function, it is
not \si additive, as we prove in the following Section~\ref{sec:box-counting}.
Thus we call $\uhs^\phi(E)$ the \emph{box-counting submeasure induced by $\phi$}.

General reference regarding the (sub)measures 
introduced in this section:~\cite{MR3114775}.

\section{Box-counting submeasure is not a measure}\label{sec:box-counting}
Box-counting $\uhs^\phi$, being a result of Method I, is surely a submeasure,
i.e., it is \si subadditive.
In this section we prove that in most cases it is not 
a measure. We first prove a Polish space theorem and then extend it to analytic spaces, 
cf.~Theorem~\ref{upper2}.
As a by-product, we prove that it is semifinite.
We suspect that it is not inner regular, however, we do not have a proof.
\begin{thm}\label{upper1}
Let $p>0$. Let $X$ be a Polish space and $\phi$ a continuous gauge 
such that $\uhs^\phi(U)\geq p$ for each nonempty open set $U$.
Then there is a nonempty compact set $C\subs X$ such that 
$\uhs^\phi(U)=\uhs_0^\phi(U)=p$ 
for each nonempty relatively open set $U\subs K$.
\end{thm}
\begin{proof}
We build a finitely branching tree $T\subs\pset$ and a scheme $\seq{U_s:s\in T}$ 
of closed sets. We provide $T$ with the lexicographic order: 
$s\prec t$ if either $s\subsetneq t$ or $s(n)<t(n)$ 
where $n$ is the first number for which $s(n)\neq t(n)$.

We will recursively define the tree $T$ and for each $s\in T$ 
a closed set $U_s\subs X$, a finite set $F_s\subs U_s$, 
points $x_s\in X$ and positive real numbers $r_s<\eps_s<\frac1{\abs s}$ such that
\begin{enuma}
\item $U_s\supseteq U_t$ if $s\subs t$ and $U_s\cap U_t=\emptyset$ if $s,t$ are incompatible,
\item $r_t>r_s$ and $\eps_t>\eps_s$ if $t\prec s$,
\item $\eps_s<r_t$ if $t\prec s$,
\item $\phi(r)<\phi(r-2\eps_s)+\dfrac{1}{\abs t\abs{F_t}}$ for all $r>0$ if $t\prec s$,
\item $\diam U_s<\eps_s$,
\item $F_s=\{x_{s\concat i}:s\concat i\in T\}$ is $r_s$-separated, 
\item $d(x_u,x_v)>r_s+\eps_u+\eps_v$ for distinct $x_u,x_v\in F_s$,
\item $\sum_{t\prec s}\abs{F_t}\phi(\eps_s)<\frac1{\abs s}$,
\item $p-\frac1{\abs s}<\abs{F_s}\phi(r_s)\leq p$,
\item $\forall r>0$ $\forall F\subs F_s$ $r$-separated $\abs F\phi(r)\leq p$,
\item $\diam_\rho U_s<\frac1{\abs s}$, where $\rho$ is any complete metric on $X$.
\end{enuma}
Choose $\eps_\emptyset$ such that $\phi(\eps_\emptyset)< p/2$. Pick arbitrary $x\in X$ and let $U_\emptyset=B(x,\eps_\emptyset/3)$. We proceed by recursion with respect to the order $\prec$.
Suppose $U_t,F_t,\eps_t,r_t$ are defined for all $t\prec s$ and let $s^-$ and $s^+$ be the predecessor and successor of $s$ in $\prec$ and $s^\uparrow$ the parent of $s$ in the tree. Consider the point $x_s\in F_{s^\uparrow}$. Choose $\eps_s>0$ small enough to satisfy (b), (c) and (f).
Adjust $\eps_s$ if necessary to achieve (a) and (k).
Further adjustments of $\eps_s$: to get (g), note that since $F_s$ is finite, there is $r>r_s$ such that $F_s$ is still $r$-separated, let $\eps=\frac{r-r_s}{2}$ and require that $\eps_t<\eps$ for any $t\succ s$.
To get (d) recall that $\phi$ is (uniformly) continuous, so for $\eps=\tfrac{1}{\abs t\abs{F_t}}$ there is $\del>0$ such that 
$\phi(r)<\phi(r-\del)+\eps$. Require $\eps_s<\del/2$ for all $s\succ t$.  Let $U_s=B(x_s,\eps_s/3)$. 

The next goal is to find $F_s$ and $r_s$.
By assumption, $\uhs^\phi_0(U_{s^\uparrow})\geq p$.
Therefore there is an arbitrarily small $\del_s>0$ and a finite $\del_s$-separated set $G\subs U_s$
such that $\abs G\phi(\del_s)>p-\frac1{\abs s}$.
For each $F\subs G$ and $r\in[\del_s,\eps_s]$ consider the quantities 
\begin{alignat*}{2}
  &\Abs r_F&&=\max\{\abs H\phi(r):H\subs F\text{ is $r$-separated}\}, \\
  &\Abs F&&=\sup\{\Abs r_F:\del_s\leq r\leq\eps_s\}.
\end{alignat*}
We look for a set $F_s$ and $r_s>0$ that would satisfy (i) and (j).
Here is how to find them: enumerate $G=\{g_1,g_2,\dots,g_n\}$
and let $G_i=\{g_1,\dots,g_i\}$.
Note that
\[
  0=\Abs{G_0}\leq\Abs{G_1}\leq\dots\leq\Abs{G_n}>p-\frac1{\abs s}.
\]
It is also clear that $\Abs{G_i}$ and $\Abs{G_{i+1}}$ differ by
at most $\phi(\eps_s)$ which is by (h) less than $\frac1{\abs s}$.
So there must be $i$ such that $p-\frac1{\abs s}<\Abs{G_i}<p$
and for this $i$ there is $r\in[\del_s,\eps_s]$ such that
$p-\frac1{\abs s}<\Abs r_{G_i}$. Let $r_s=r$ and let
$F_s$ be the subset of $G_i$ for which $\abs{F_s}\phi(r_s)=\Abs{r_s}_{G_{i}}$.
It is clear that (i) holds and also (j) holds for all $r\in[\del_s,\eps_s]$; 
and (j) for $r\notin[\del_s,\eps_s]$ holds for trivial reasons.

We finished the construction of $T$ and the scheme $\seq{U_s:s\in T}$. 
For each $f\in [T]$ let $e(f)$ be the unique point 
in the intersection $\bigcap_{n\in\Nset}U_{f\rest n}$.
Consider the set $K=e([T])$. Write also $K_s=e([T_s])$ for any $s\in T$.
It is clear that 
\begin{alignat*}{2}
  &K&&=\bigcup_{f\in\Pset}\bigcap_{n\in\Nset}
    U_{f\rest n}=\bigcap_{n\in\Nset}\bigcup_{s\in T\cap\Nset^n}U_s,\\
  &K_s&&=\bigcup_{s\subs f\in\Pset}\bigcap_{n\in\Nset}U_{f\rest n}
    =\bigcap_{n\geq\abs s}\bigcup_{s\subs t\in T\cap\Nset^n}U_t.
 \end{alignat*}
It is also clear that since $T$ is finitely branching, the set $K$ is compact.
\begin{claim}
$\uhs^\phi_0(K_s)\geq p$ for each $s\in T$.
\end{claim}
\begin{cproof}
Let $t\supseteq s$. Consider the set $U_t$. For each $x_v\in F_t$ there is a point 
$y_v\in U_v\cap K$. By (g) the set $Y=\{y_v:v\in F_t\}\subs K$ is $r_t$-separated
and since $\abs Y=\abs{F_t}$, (i) yields $\hsm^\phi_{r_t}(K_s)\geq p-\frac1{\abs t}$.
Let $\abs t\to \infty$ to get the claim.
\end{cproof}
\begin{claim}
$\uhs^\phi_0(K)\leq p$.
\end{claim}
\begin{cproof}
We need to estimate $\hsm^\phi_r(K)$ from above for all $r$ small enough. 
So suppose that $r>0$; if it is small enough, then there is $s\in T$ 
such that $r_s\leq r<r_{s^-}$. Let $m=\abs s$. 
We will consider the family $\{K_t:t\in T\cap\Nset^m\}$ that covers $K$. 
Let $G\subs K$ be an $r$-separated set.

\noindent\textbullet{}
First suppose that $r_s\leq r\leq\eps_s$.

{\scriptsize$\blacktriangleright$}
Consider the set $G\cap U_s$. If $s\concat i\in T$, then $G\cap U_{s\concat i}$ contains at most one point, because $\diam U_{s\concat i}<\eps_{s\concat i}<\eps_{s^+}<r_s\leq r$.
Let $F=\{x_{s\concat i}:G\cap U_{s\concat i}\neq\emptyset\}$.
We have $\abs F=\abs{G\cap U_s}$ and $F\subs F_s$ is $(r-2\eps_{s^+})$-separated. Therefore
\begin{align}
  \abs{G\cap U_s}\phi(r)&\leq\abs F\phi(r)\leq
  \abs F(\phi(r-2\eps_{s^+})+\tfrac1{\abs s\abs{F_s}}) \label{tree1} \\
  &\leq \abs F\phi(r-2\eps_{s^+})+\tfrac{\abs F}{\abs s\abs{F_s}}
  \leq p+\tfrac1m \notag
\end{align}
by (j) and (d).

{\scriptsize$\blacktriangleright$}
Next consider the sets $G\cap U_t$ for $t$ to the right of $s$.
Write $L^+=\{t\in T\cap\Nset^m:t\succ s\}$ and $A=\{t^\uparrow:t\in L^+\}$.

For the same reason as above, $G\cap U_t$ contains at most one point for each $t\in L^+$.
Therefore $\abs{G\cap U_a}\leq\abs{F_a}$ for all $a\in A$. Therefore
\begin{equation} \label{tree2}
  \aabs{G\cap\bigcup_{t\in L^+}U_t}\leq\sum_{a\in A}\abs{F_a}.
\end{equation}

{\scriptsize$\blacktriangleright$}
Finally consider the sets $G\cap U_t$ for $t$ to the left of $s$.
Write $L^-=\{t\in T\cap\Nset^m:t\prec s\}$ and $B=\{t\concat i\in T: t\in L^-\}$.
The intersection $G\cap U_b$ contains at most one point for all $b\in B$ since $b\succ s$ for all $b\in B$. Therefore $\abs{G\cap U_t}\leq\abs{F_t}$ for all $t\in L^-$ and we have
\begin{equation} \label{tree3}
  \aabs{G\cap\bigcup_{t\in L^-}U_t}\leq\sum_{t\in L^-}\abs{F_a}.
\end{equation}
Since $t\prec s$ for all $t\in A\cup L^-$ and $A\cap L^-=\emptyset$, 
combining with \eqref{tree2} and \eqref{tree3} with (h) yields
\begin{equation} \label{tree4}
  \aabs{G\cap\bigcup\{U_t:t\in T\cap\Nset^m, t\neq s\}}\phi(r)
  \leq\sum_{t\prec s}\abs{F_t}\phi(\eps_s)<\tfrac1m.
\end{equation}
In summary, \eqref{tree4} with \eqref{tree1} gives
\begin{equation} \label{tree5}
  \abs{G}\phi(r)<p+\tfrac2m.
\end{equation}

\noindent\textbullet{}
Now suppose that $\eps_s<r<r_{s^-}$. Using exactly the same reasoning as above we get
\begin{equation}\label{tree6}
  \abs{G\cap U_{s^-}}\phi(r)\leq p+\tfrac1m
\end{equation}
and
\begin{equation} \label{tree7}
  \aabs{G\cap\bigcup\{U_t:t\in T\cap\Nset^m, t\neq s^-\}}\phi(r)
  \leq\sum_{t\prec s^-}\abs{F_t}\phi(\eps_{s^-})<\tfrac1m.
\end{equation}
Combine \eqref{tree6} and \eqref{tree7} to get
\begin{equation} \label{tree8}
  \abs{G}\phi(r)<p+\tfrac2m.
\end{equation}
Now \eqref{tree5} and \eqref{tree8} prove that $\abs{G}\phi(r)<p+\frac2{\abs s}$
holds for any $s\in T$, each $r\in[r_s,r_{s^-})$ and any $r$-separated set $G$, so letting $\abs s\to\infty$ gives $\uhs^\phi_0(K)\leq p$.
\end{cproof}
We proceed with the proof of the theorem.
The second claim obviously yields $\uhs^\phi(K)\leq\uhs^\phi_0(K)\leq p$.
Let $U$ be open and $U\cap K\neq\emptyset$
and suppose for contradiction that $\uhs^\phi(U\cap K)< p$.
Then there is a countable cover $\{E_n:n\in\Nset\}$ of $U\cap C$ such that
$\sum_n\uhs^\phi_0(E_n)< p$ and \emph{a fortiori} $\uhs^\phi_0(E_n)< p$
for all $n$. We may suppose all $E_n$'s closed, so by the Baire Category Theorem there is $E_n$ that has a nonempty interior and therefore contains $K_s$ for some $s\in T$. Consequently 
$\uhs^\phi_0(K_s)< p$, which contradicts the first claim.
\end{proof}
Let $p>0$. Say that $\uhs^\phi$ is \emph{$p$-bounded} on a set $E$ if there 
is a countable cover $\{E_n:n\in\Nset\}$ of $E$ such that $\forall n\ \uhs^\phi(E_n)<p$.
%

\begin{thm}\label{upper2}
Let $X$ be an analytic space. 
Let $\phi$ be a  continuous gauge and $p>0$. 
Then either $\uhs^\phi$ is $p$-bounded on $X$,
or else there is a nonempty compact set $K\subs X$ such that 
$\uhs^\phi(U)=\uhs_0^\phi(U)=p$ for each relatively open nonempty set $U\subs K$.
\end{thm}
\begin{proof}
We will use the famous Solecki's theorem~\cite{MR1295987} that asserts 
that if $\FF$ is a family of closed sets in a Polish space $Y$ and 
$X\subs Y$ and analytic set, then either $X$ is covered by countably many sets from $\FF$ 
or else there is a $G_\del$-set $G\subs X$ such that no nonempty relatively open set 
$U\subs X$ can be covered by countably many sets from $\FF$.

Let $Y$ be the completion of $X$ and
$\FF=\{F\subs Y: F\text{ is closed, }\uhs^\phi_0(F)<p\}$.
Suppose that $X$ does not admit a countable cover by sets from $\FF$.
Then there is a $G_\del$-set $G\subs X$ such that no nonempty relatively open set 
$U\subs X$ can be covered by countably many sets from $\FF$. 
Since $\uhs^\phi_0$ is not increased by the closure, 
if there were a nonempty relatively open set $U\subs X$ such that $\uhs^\phi(U)<p$, 
it would belong to $\FF$. 
So $G$ satisfies the assumptions of Theorem~\ref{upper1}.
Hence it contains a compact set $C$ with the required properties.
\end{proof}

\begin{coro}\label{main3}
Let $X$ be an analytic space and $\phi$ a continuous gauge. Then 
\begin{enum}
\item $\uhs^\phi$ is semifinite on $X$,
\item if $\uhs^\phi$ is a measure, then it is \si finite.  
\end{enum}
\end{coro}
\begin{proof}
(i) Let $B\subs X$ be any Borel set.
If $\uhs^\phi(B)$ is \si finite, then it is clearly semifinite. 
If it is not \si finite, then it is $p$-bounded for no $p>0$
and consequently $B$ contains, for any value $p>0$, a compact set of measure $p$
witnessing thus semifiniteness.

(ii) We just showed that if $\uhs^\phi$ is not \si finite on $X$, 
then it is $p$-bounded for no $p>0$.
Therefore by Theorem~\ref{upper2} $\uhs^\phi$ is not a measure. 
\end{proof}

Note that Theorem~\ref{upper1} also provides examples of finite 
box-counting submeasures that are not measures, so \si finiteness of 
$\uhs^\phi$, while necessary for $\uhs^\phi$ being a measure, 
is by no means sufficient.
\begin{coro}\label{euclid3}
If $0<s<n$, then $\uhs^s$ on $\Rset^n$ 
\begin{enum}
\item is not a measure,
\item it is semifinite.
\end{enum}
\end{coro}
\begin{question}
Suppose $0<s<n$. Is $\uhs^s$ on $\Rset^n$ inner-regular?
\end{question}
\subsection*{Corrigendum}
The paper~\cite{MR3114775} by the second author makes use of the box-counting 
submeasure. The assumption, borrowed from~\cite{MR2288081}, 
that $\uhs^\phi$ is a metric outer measure is assumed throughout the paper. 
By our theorems, this is false for most cases. 
A detailed review of~\cite{MR3114775} resulted in the following corrections.

\noindent\textbullet{}
The sentence on page 398
``It is easy to check that $\hsm^g_0$ is a Borel-regular metric pre-measure
(though it does not have to be subadditive) and thus $\hsm^g$ is a Borel-
regular outer measure'' must be replaced with
``It is easy to check that $\hsm^g_0$ is a Borel-regular pre-measure
(though it does not have to be subadditive) and thus $\hsm^g$ is a Borel-
regular submeasure.''

\noindent\textbullet{}
Likewise, in Lemma~2.6(i) the statement is correct for $\pack^g_{\Delta,0}$,
but for $\uhs_{\Delta,0}^g$ the word ``metric'' must be dropped,
and in Lemma~2.6(iii) the statement is correct for $\pack^g_{\Delta}$,
but for $\uhs_{\Delta}^g$ the word ``measure'' must be replaced with ``submeasure''.

\noindent\textbullet{}
Theorem 3.9(i) must be replaced with 
``$\displaystyle\uhs^{gh}(E)\geq\inf_{x\in X}\underrightarrow{\hsm}^g(E_x)\cdot\uhs^h(X)$''.

\noindent\textbullet{}
All other statements of the paper~\cite{MR3114775} are correct.

\section{Hewitt-Stromberg measures are inner regular}\label{sec:LHS}

In this section we prove that if $\phi$ is a continuous gauge, then 
the Hewitt-Stromberg measure induced by $\phi$ on an analytic space is inner
regular.
\begin{thm}\label{lhsir}
Let $X$ be an analytic metric space and $\phi$ a continuous gauge.
Then $\lhsp$ is inner regular.
\end{thm}
We fix a continuous gauge $\phi$.  For a set $A$ in a metric space and $r>0$ we 
write $\lambda_r(A)=C_r(A)\cdot\phi(r)$.
\begin{lem}\label{Lemmainner}
If $A$ is a set in a metric space and $I\subs(0,\infty)$ a compact set and $p>0$
such that $\lambda_r(A)>p$ for each $r\in I$, then there is a finite set $F\subs A$ 
such that $\lambda_r(F)>p$ for each $r\in I$.
\end{lem}
\begin{proof}
By assumption, for each $r\in I$ there is a finite $r$-separated set $F_r\subs A$ 
such that $\abs{F_r}\cdot\phi(r)>p$. By the continuity of $\phi$ and the finiteness 
of $F_r$ there is $\eps_r>0$ such that 
\begin{enuma}
\item $F_r$ is $r$-separated,
\item $\abs{F_r}\cdot\phi(r-\eps_r)>p$.
\end{enuma}
Consider the open cover $\{(r-\eps_r,r+\eps_r):r\in I\}$. Choose a finite subcover 
$\{(s-\eps_s,s+\eps_s):s\in S\}$ and let $F=\bigcup_{s\in S}F_s$.
If $r\in I$, then there is $s\in S$ such that $r>s-\eps_s$. Therefore (a) and (b) 
yield
\[
  \lambda_r(F)\geq\abs F\phi(s)\geq\abs{F_s}\phi(s)\geq p. \qedhere
\]
\end{proof}
Say that $\lhsp_0$ is \emph{infinite everywhere} on a set $A$ in a metric space if
$\lhsp_0(V)=\infty$ for each nonempty relatively open set $V\subs A$.
\begin{thm}\label{LHS101}
Let $X$ be a Polish space. 
Suppose that $\lhsp_0$ is infinite everywhere on $X$.
Then there is a compact set $K\subs X$ such that  
$\lhsp_0$ is infinite everywhere on $K$.
\end{thm}
\begin{proof}
Let $\rho$ a complete metric on $X$. Note that while quantities $\lambda_r(A)$
are considered in the original metric, the balls are defined in the metric $\rho$.

We construct an increasing sequence $F_0\subs F_1\subs F_2\subs\dots$
of finite subsets of $X$ and a sequence $r_n\downarrow0$ subject to the following conditions.
\begin{enuma}
\item $F_{n+1}\subs B_\rho(F_n,2^{-n})$,
\item $\forall x\in F_n\ \forall r\leq r_n\ \lambda_r(B_\rho(x,2^{-n-1}))>n$,
\item $\forall x\in F_n\ \forall r\in[r_{n+1},r_n]\ 
  \lambda_r(F_{n+2}\cap B_\rho(x,2^{-n-1}))>n$
\end{enuma}
Let $F_0=F_1$ be an arbitrary singleton and $r_0=1$.
We proceed by recursion.
Suppose that $F_n,F_{n+1}$ and $r_n$ have been constructed.

\noindent\textbullet{}
Choose $r_{n+1}\leq\frac12 r_n$ such that 
\begin{equation}\label{ind1}
  \forall r\leq r_{n+1}\ \forall x\in F_{n+1}\quad \lambda_r(B_\rho(x,2^{-n-2}))>n+1.    
\end{equation}
It is possible since $\lhsp_0$ is infinite everywhere and $F_{n+1}$ is finite.
Note that \eqref{ind1} is nothing but (b) for $n+1$.

\noindent\textbullet{}
By Lemma~\ref{Lemmainner} and (b), for each $x\in F_n$ there is a finite set 
$H_x\subs B_\rho(x,2^{-n-1})$ such that
$\forall r\in[r_{n+1},r_n]\ \lambda_r(H_x)>n$.
Put $F_{n+2}=F_{n+1}\cup\bigcup\{H_x:x\in F_n\}$.
Thus (a) holds for $n+1$. Also (c) holds for $n$ by the choice of the sets $H_x$.
The recursion is complete.

Let $F=\bigcup_{n\in\Nset}F_n$ and $K=\clos F$.
Using repeatedly (a) yields 
\[
  \forall n>1\quad F\subs B_\rho\Bigl(F_n,\sum_{i\geq n-1}2^{-i}\Bigr)=B_\rho(F_n,2^{2-n}) 
\]
Since $F_n$'s are finite, 
$F$ is totally bounded in the complete metric $\rho$. Therefore $K$ is compact.

It remains to show that $\lhsp_0$ is infinite everywhere on $K$.
So let $V\subs K$ be relatively open and nonempty. There is $x\in F$ such that 
$\fmany n$ $K\cap B_\rho(x,2^{-n-1})\subs V$.
Therefore by (c)
\[
  \fmany n\ \forall r\in[r_{n+1},r_n]\
  \lambda_r(V)\geq\lambda_r(F_{n+2}\cap B_\rho(x,2^{-n-1}))>n
\]
and consequently
\[
  \lhsp_0(V)\geq\liminf_{r\to0}\lambda_r(V)\geq\liminf_{n\to\infty}n=\infty.
  \qedhere
\]
\end{proof}
\begin{proof}[{\rm\textbf{Proof of Theorem~\ref{lhsir}}}]
If $\lhs^\phi$ is \si finite, then it is automatically inner regular.
If it is not \si finite, then proceed as in the proof of Theorem~\ref{upper2}:
Apply Solecki Theorem and use 
$\FF=\{F\text{ closed}:\lhs_0^\phi(F)<\infty\}$ to find a Polish subspace $G\subs X$
such that $\lhs_0^\phi$ is infinite everywhere on $G$, and then apply Theorem~\ref{LHS101}.
\end{proof}
\begin{coro}\label{euclid4}
If $0<s\leq n$, then $\lhs^s$ on $\Rset^n$ is inner regular.
\end{coro}

\section{Lower packing measures}
\label{sec:packing}

The goal of this section is to prove that in $\Rset^n$, the measure $\lpack^s$
is neither inner regular nor semifinite if $0<s<n$. The technique we develop here
will be useful also in the next section.

We begin with constructing countable sets that will later serve
as building blocks for the construction showing failure of semifiniteness of
the lower packing measure. We will also see that
$\lhs^{\phi}_0(E)<\infty\Rightarrow\lpack^{\phi}_0(E)<\infty$ fails,
contrasting Proposition~\ref{00}.

We will deal with infinite subsets of $\Nset$.
Recall that, for a set $I\subs\Nset$, the quantity
\[
  \ldens I =\liminf_{n\to\infty}\frac{\abs{I\cap n}}{n}
\]
is called the \emph{lower density of $I$}.

We fix $s\in(0,1)$ and $t-\frac1s-1$ throughout this section.
\begin{prop}\label{zzz}
For each $I\subs\Nset$ let
$\zzz_I=\{(n+1)^{-t}:n\in I\}\subs\Rset$.
\begin{enum}
  \item If $\ldens I=0$, then
  $\lhs^{s}_0(\zzz_I)=\lpack^{s}_0(\zzz_I)=0$,
  \item If $\ldens I>0$, then
  $0<\lhs^{s}_0(\zzz_I)<\infty$ and $\lpack^{s}_0(\zzz_I)=\infty$,
  \item $\uhs^s_0(\zzz_{\Nset})<\infty$.
\end{enum}
\end{prop}
\begin{proof}
For each $n\in\Nset$ put $r_n=(n+1)^{-t}$, $d_n=r_n-r_{n+1}$.
By straightforward cal\-cu\-la\-tion
\begin{equation}\label{trivial}
  \lim_{n\to\infty} (n+1)d_n^s=\lim_{n\to\infty}nd_n^s=1-s.
\end{equation}
We prove (i). Let $I\subs\Nset$ and suppose $\ldens I=0$.
Choose a strictly increasing sequence $\seq{n_i:i\in\Nset}$ such that
\[
  \frac{\abs{I\cap n_i}}{n_i}<\frac1{i^2}
\]
and put $\del_i=\bigl(\frac{i}{n_i}\bigr)^{1/s}$.
Then $\del_i^s=\frac{i}{n_i}$ and
$\del_i^{s-1}=\bigl(\frac{n_i}{i}\bigr)^t$.

For each $i$, the set $\zzz_I$ is obviously covered by
the interval $[0,r_{n_i}]$ and the finite set $\{r_k:k\in I\cap n_i\}$.
Since $C_{\del_i}(\{r_k:k\in I,k<n_i\})=\abs{I\cap n_i}$,
we have
\[
  C_{\del_i}(\{r_k:k\in I,k<n_i\})\cdot\del_i^s\leq
  \frac{n_i}{i^2}\ \frac{i}{n_i}=\frac 1i.
\]
Since $C_{\del_i}([0,r_{n_i}])\leq r_{n_i}/\del_i$, we have
\[
  C_{\del_i}([0,r_{n_i}])\del_i^s\leq r_{n_i}\del_i^{s-1}\leq
  (n_i+1)^{-t}\left(\frac{n_i}{i}\right)^t<\frac1{i^t}.
\]
Combine the two estimates to get
$C_{\del_i}(\zzz_I)\del_i^s\leq \frac1i+\frac1{i^t}$ and let $i\to\infty$
to conclude that $\lhs^{s}_0(\zzz_I)=0$.
By Proposition~\ref{00}, $\lpack^{s}_0(\zzz_I)=0$ as well. (i) is proved.

Next we prove (ii). Let $ p=\ldens I>0$.
Let $\Del$ be an arbitrary scale.
Choose from $\Del$ a strictly decreasing sequence $\del_i\to0$
that tends to $0$ rapidly enough to make the sequence of integers
\begin{equation}\label{nj}
  n_i=\min\{n\in I:\del_i\geq d_n\}
\end{equation}
satisfy
\begin{equation}\label{rapid}
  \frac{n_{i-1}}{n_i}\leq \frac p4,
  \qquad \frac{\abs{I\cap n_i}}{n_i}>\frac p2.
\end{equation}
According to~\eqref{trivial} we may also assume $n_id_{n_i}^s>\frac{1-s}{2}$.
For each $i\in\Nset$ set
$\pi_i=\{(r_n,\del_i):n\in I\cap[n_{i-1},n_i)\}$.
We claim that the family $\pi=\bigcup_{i\in\Nset}\pi_i$ is a packing
of $\zzz_I$.
Indeed, if $n<m$ and $(r_n,\del_i)\in\pi_i$, then
$\abs{r_n-r_m}\geq d_n>\del_i$.
It is obvious that $\pi$ is $\Del$-valued.
We show that $\sum_{(r,\del)\in\pi}\del^s=\infty$.
\begin{align*}
\sum_{(r,\del)\in\pi}\del^s&=
\sum_{i=1}^\infty\sum_{(r,\del_i)\in\pi_i}\del_i^s=
\sum_{i=1}^\infty\del_i^s\abs{I\cap[n_{i-1},n_i)}\\
&\overset{\eqref{nj}}{\geq}
\sum_{i=1}^\infty d_{n_i}^s\abs{I\cap[n_{i-1},n_i)}
\geq
\sum_{i=1}^\infty n_id_{n_i}^s\frac{\abs{I\cap n_i}-n_{i-1}}{n_i}\\
&\overset{\eqref{rapid}}{\geq}
\sum_{i=1}^\infty \frac{1-s}{2}\left(\frac p2-\frac p4\right)
=\infty
\end{align*}
As $\Del$ was arbitrary, $\lpack^{s}_0(\zzz)=\infty$ follows. By
Proposition~\ref{00}, $\lhs^s_0(\zzz_I)>0$.
(ii) is proved.

To prove (iii), i.e.~$\uhs^s _0(\zzz_\Nset)<\infty$, we fix $\del>0$
and estimate $C_\delta(\zzz_\Nset)\del^s$.
Let $d_n\leq\del<d_{n-1}$.
The set $\zzz_\Nset$ is obviously covered by
the finite set $\{r_0,r_1,\dots,r_{n-1}\}$ and the interval $[0,r_n]$.
Since $C_\del(\{r_0,r_1,\dots,r_{n-1}\})=n$, we have,
for $\delta$ small enough,
by~\eqref{trivial}
\[
  C_\del(\{r_0,r_1,\dots,r_{n-1}\})\del^s\leq
  nd_{n-1}^s\leq 2(1-s).
\]
Since $C_\del([0,r_n])\leq r_n/\del$, we have, again by~\eqref{trivial},
\[
  C_\del([0,r_n])\del^s\leq r_n\del^{s-1}\leq r_nd_n^{s-1}=
  (n+1)^{-t}d_n^{-ts}=\bigl((n+1)d_n^s\bigr)^{-t}
  \leq \left(\tfrac{1-s}{2}\right)^{-t}.
\]
Combine the two estimates to get
$C_\del(\zzz_\Nset)\del^s\leq 2(1-s)+\left(\tfrac{1-s}{2}\right)^{-t}$
and let $\del\to0$.
\end{proof}

We now show that the lower packing measures on the line are not semifinite.

Recall that if $E$ is a Borel set, a Borel measure $\mu$ is
\emph{degenerate} on $E$ if $\mu(B)=0$ or $\mu(B)=\infty$
for each Borel set $B\subs E$.

We shall make use of a directed variation Hewitt-Stromberg measure. 
Write $E_n\upto E$ to denote that $\seq{E_n}$ is an
increasing sequence of sets with union $E$.
\begin{equation}\label{eq:direct}
  \dhs^{\phi}(E)=\liminf_{E_n\upto E}\lhs^{\phi}_0(E_n)=
  \inf\left\{\sup\nolimits_n
  \lhs^{\phi}_0(E_n):E_n\upto E\right\}.
\end{equation}

The following is well-known.
Every finite Borel measure $\mu$ on a set $E$
satisfies the property known as \emph{weak distributivity}:
If $\seq{E_n^k:n,k\in\Nset}$ is a matrix of Borel sets such that $E_n^k\upto E$
for every $k$, then there is an increasing sequence of Borel sets
$\seq{A_i:i\in\Nset}$ such that
\begin{itemyze}
\item $\forall i\ \forall k\ \exists n\ A_i\subs E_n^k$,
\item $\mu\bigl(E\setminus\bigcup_{i\in\Nset}A_i\bigr)=0$.
\end{itemyze}
\begin{lem}\label{degen}
If $\dhs^{s}(X)=0$, then $\lpack^{s}$ is degenerate on $X$.
\end{lem}
\begin{proof}
Let $E\subs X$ be such that $\lpack^{s}(E)<\infty$. We show that
$\lpack^{s}(E)=0$.

For each $k\in\Nset$ choose an increasing sequence of sets $E_n^k\upto E$
such that $\lhs^{s}_0(E_n^k)\leq 2^{-k}$.
Since $\lpack^{s}(E)<\infty$, the restriction of $\lpack^{s}$ to the subsets of $E$
is weakly distributive. Hence there is an increasing sequence of sets
$\seq{A_i:i\in\Nset}$ such that
\begin{enuma}
\item for all $i,k$ there exists $n$ such that $A_i\subs E_n^k$,
\item $\lpack^{s}\bigl(E\setminus\bigcup_{i\in\Nset}A_i\bigr)=0$.
\end{enuma}
(a) gives $\lhs^{s}_0(A_i)\leq \lim_{k\to0}2^{-k}=0$ for every $i$.
Hence, by Proposition~\ref{00}, also $\lpack^{s}_0(A_i)=0$.
Therefore $\lpack^{s}\bigl(\bigcup_{i\in\Nset}A_i\bigr)=0$.
By (b), $\lpack^{s}(E)=0$.
\end{proof}

Fix $s\in(0,1)$ and let $t=\frac1s-1$. We will now construct a compact set $\xxx\subs\Rset$
such that $\lpack^{s}(\xxx)$ is not \si finite but $\dhs^{s}(\xxx)=0$.
It will follow that $\xxx$ is the set exhibiting non-semifiniteness of
$\lpack^{s}$ on $\Rset$.

The set $\xxx$ is built from the sets $\zzz_I$ of Proposition~\ref{zzz} and
the Cantor cube $\Cset$. For technical reasons we
work only with sequences with initial term $1$.
Denote this subspace $\CCset=\{x\in\Cset:x(0)=1\}$. It is obviously
homeomorphic to $\Cset$. A similar notation is introduced for short sequences:
$\ccset=\{p\in\cset:p(0)=1\}$.
Provide $\CCset$ with the lexicographic order.

For $x\in\CCset$, let $\tau_x$ be the unique (finite or infinite)
increasing sequence that enumerates the support of $x$.
In more detail:
Denote $\spt x=\{i\in\Nset:x(i)=1\}$ the support of $x$.
Define $\tau_x(0)=0$  and proceed by induction:
\[
  \tau_x(n+1)=\min\bigl(\spt x\setminus[0,\tau_x(n)]\bigr)\quad
    \text{if $\spt x\nsubseteq[0,\tau_x(n)]$,}
\]
so that $\dom\tau_x=\abs{\spt x}$.

It will be convenient to write $t=\frac1s-1$.
Choose a strictly decreasing sequence $\gamma:\Nset\to(0,\infty)$
subject to the following conditions.
\begin{align}
  &\gamma(n)<\gamma(n-1)\bigl((1+\tfrac1n)^t-1\bigr), \label{C1}\\
  &\gamma(n)\geq\sum_{j=n+1}^\infty\gamma(j), \label{C2}\\
  &\sum_{j=n}^\infty2^{j(2t+1)}\gamma(j)\leq2^{-n}.\label{C3}\\
\shortintertext{Note that \eqref{C1} yields}
  \exists q\ \forall n\quad  &\gamma(n)\leq\gamma(0)\,\frac{q^n}{n!}\label{C4}.
\end{align}
$\seq{q^n/n!:n\in\Nset}$ with a properly chosen constant $q$
is an example of such a sequence.
Define a function $\embed:\CCset\to\Rset$ by
\[
  \embed(x)=\sum_{n+1\in\dom\tau_x}\frac{\gamma(\tau_x(n))}{\tau_x^t(n+1)}.
\]
\begin{defn}
$\xxx=\{\embed(x):x\in\CCset\}$
\end{defn}
\begin{prop}\label{identify}
The mapping $\embed:\CCset\to\xxx$ is an order preserving homeomorphism.
\end{prop}
\begin{proof}
Let $x,y\in\CCset$, $x<y$. Use the following notation:
\begin{itemyze}
\item
$n\in\Nset$ denotes the first integer for which $x(n)=0$ and $y(n)=1$,
\item
$\kappa=\max\{i<n:x(i)=1\}$,
\item
$i\in\Nset$ denotes the integer satisfying $\tau_x(i)=\kappa$,
\item
$\displaystyle S=\sum_{j<i}\frac{\gamma\tau_x(j)}{\tau_x(j+1)^t}$.
\end{itemyze}
We first estimate $\embed(y)$ and $\embed(x)$. Since
\begin{align*}
  \embed(y)&=S+\frac{\gamma\tau_y(i)}{\tau_y(i+1)^t}
        +\sum_{j>i}\frac{\gamma\tau_y(j)}{\tau_y(j+1)^t},\\
  \embed(x)&=S+\frac{\gamma\tau_x(i)}{\tau_x(i+1)^t}
        +\sum_{j>i}\frac{\gamma\tau_x(j)}{\tau_x(j+1)^t}
\end{align*}
and $\tau_y(i+1)=n<\tau_x(i+1)$, using~\eqref{C2} we get
\begin{align*}
  S+\frac{\gamma(\kappa)}{n^t}\leq
    \embed(y)&\leq S+\frac{\gamma(\kappa)}{n^t}
    +\sum_{j=n}^\infty\frac{\gamma(j)}{(j+1)^t}\leq
    S+2\frac{\gamma(\kappa)}{n^t},\\
  S\leq \embed(x)&\leq
        S+\frac{\gamma(\kappa)}{(n+1)^t}
        +\sum_{j=n+1}^\infty\frac{\gamma(j)}{(j+1)^t}
        \overset{\eqref{C2}}{\leq}
        S+\frac{\gamma(\kappa)}{(n+1)^t}+\frac{\gamma(n)}{(n+1)^t}.
\end{align*}
Therefore
\begin{align*}
  \embed(y)-\embed(x)&\geq\gamma(\kappa)\left(\frac{1}{n^t}-\frac{1}{(n+1)^t}\right)
  -\frac{\gamma(n)}{(n+1)^t}\\
  &\geq
  \frac{1}{(n+1)^t}\left[\gamma(n-1)\left((1+\tfrac1n)^t-1\right)-\gamma(n)\right].
\end{align*}
The term in square brackets is by~\eqref{C1} positive.
Therefore $\embed(y)-\embed(x)>0$, which shows that $r$ is order preserving,
and in particular one-to-one.
Since $\CCset$ is compact, $r$ is a homeomorphism as long as it is
continuous.
By the above estimates
\begin{equation}\label{rxy}
  \embed(y)-\embed(x)\leq\frac{2\gamma(\kappa)}{n^t}.
\end{equation}
Therefore $\embed(y)-\embed(x)\leq\frac{2\gamma(0)}{n^t}$. Hence
$\embed(y)-\embed(x)$ is small if $n$ is large, 
which is enough for continuity of $\embed$.
\end{proof}
This proposition says that $\xxx$ is isometric to $\CCset$ provided with
the metric $d(x,y)=\abs{\embed(x)-\embed(y)}$ and that $\embed$ maps intervals onto
intervals of the same length. In the sequel we will thus often
identify $\xxx$ with $(\CCset,d)$.

The estimate~\eqref{rxy} can be phrased as follows.
\begin{lem}\label{diam}
Let $p\in\ccset$. Denote by $\cyl p=\{x\in\CCset:p\subs x\}$ the cone and $\kappa(p)=\max\{i<\abs{p}:p(i)=1\}$.
Then
\[
  \diam\cyl p\leq\frac{2\gamma(\kappa(p))}{\abs{p}^t}.
\]
\end{lem}
We shall use this lemma and its notation on several occasions in the
following proofs.
\begin{prop}\label{xxx}
$0<\lhs^{s}_0(V)\leq\lpack^{s}_0(V)=\infty$
for each nonempty open set $V\subs\xxx$.
\end{prop}
\begin{proof}
Let $V\subs\xxx$ be a nonempty open set.
Let $p\in\ccset$ be such that $\embed(\cyl p)\subs V$.
For each $n\geq\abs{p}$ define $x_n\in\cyl p$ thus:
\[
  x_n(i)=
  \begin{cases}
    p(i) & \text{if $i<\abs{p}$,}\\
    0    & \text{if $\abs{p}\leq i<n$,}\\
    1    & \text{if $i=n$,}\\
    0    & \text{if $i>n$.}
  \end{cases}
\]
The partial sum
\[
  S=\sum_{\tau_{x_n}(i)\leq\kappa(p)}\frac{\gamma\tau_{x_n}(i)}{\tau_{x_n}^t(i+1)}
\]
is obviously independent of $n$ and
\[
  \embed(x_n)=S+\frac{\gamma(\kappa(p))}{(n+1)^t}.
\]
Therefore the set $A=\{\embed(x_n):n\geq\abs{p}\}$ is similar to
$\zzz'=\bigl\{(n+1)^{-t}:n\geq\abs{p}\bigr\}\subs\zzz$.
Since $\zzz'$ differs from $\zzz$
by a finite set, Proposition~\ref{zzz} yields
$0<\lhs^{s}_0(\zzz')<\lpack^{s}_0(\zzz')=\infty$.
Thus also $0<\lhs^{s}_0(A)<\lpack^{s}_0(A)=\infty$.
Since $A\subs\embed(U_p)\subs V$, we are done.
\end{proof}
\begin{prop}\label{main1}
\begin{enum}
\item $\dhs^{s}(\xxx)=0$,  $\lhs^{s}_0(\xxx)<\infty$, 
\item $\lpack^{s}(U)=\infty$ for each nonempty relatively open set $U\subs\xxx$,
\item there is a countable set $Q\subs\xxx$ such that $\lhs^{s}_0(K)=0$ for every compact set $K\subs\xxx\setminus Q$. 
\end{enum}
\end{prop}
For the proof of Proposition~\ref{main1} we prepare a couple of estimates.
\begin{lem}~\label{est1}
Let $p\in\ccset$ and $\del=\gamma(\abs{p})$. Then
\[
  C_\del(\cyl p)\cdot\del^s\leq
  2\bigl(4^{t\kappa(p)}\gamma(\kappa(p))+4^{-\kappa(p)}\bigr).
\]
\end{lem}
\begin{proof}
Write $n=\abs{p}$, $\kappa=\kappa(p)$.
Let $m$ be the unique integer satisfying
\[
  m<4^{-\kappa}\del^{-s}\leq m+1.
\]
For each $j\in[n,m-1)$ define $p_j\in2^{j+1}$, an extension of $p$, by
\[
  p_j(i)=
  \begin{cases}
    p(i) & \text{if $i<n$,}\\
    0    & \text{if $n\leq i<j$,}\\
    1    & \text{if $i=j$,}
  \end{cases}
\]
and $q\in2^{m+1}$ by
\[
  q(i)=
  \begin{cases}
    p(i) & \text{if $i<n$,}\\
    0    & \text{if $n\leq i\leq m$.}
  \end{cases}
\]
It is obvious that
$\cyl p=\cyl{p_{n}}\cup\cyl{p_{n+1}}\cup\dots\cup\cyl{p_{m-1}}\cup\cyl q$.
Therefore
\begin{equation}\label{cylinders}
  C_\del(\cyl p)\leq C_\del(\cyl q)+\sum_{j=n}^{m-1}C_\del(\cyl{p_{j}}).
\end{equation}
Since $\kappa(p_j)=j$ for all $j\in[n,m)$, Lemma~\ref{diam} yields
\[
  \diam\cyl{p_j}\leq\frac{2\gamma(j)}{(j+1)^t}\leq2\gamma(n)
  =2\del,\quad j\in[n,m).
\]
Therefore
\begin{equation}\label{cylpj}
  C_\del(\cyl{p_j})\leq2,\quad j\in[n,m).
\end{equation}
Since $\kappa(q)=\kappa$, Lemma~\ref{diam} yields
\[
  \diam\cyl{q}\leq\frac{2\gamma(\kappa)}{(m+1)^t}\leq
  2\gamma(\kappa)(4^\kappa\del^s)^t=
  2\gamma(\kappa)4^{\kappa t}\del^{-s}\del
\]
because $st=1-s$. Therefore
\begin{equation}\label{cylq}
  C_\del(\cyl{q})\leq2\gamma(\kappa)4^{\kappa t}\del^{-s}.
\end{equation}
Combine~\eqref{cylpj} and \eqref{cylq} with \eqref{cylinders}
and the definition of $m$ to get
\begin{align*}
  C_\del(\cyl p)\del^s&\leq
  2\gamma(\kappa)4^{\kappa t}+2(m-1-n)\del^s\leq
  2\gamma(\kappa)4^{\kappa t}+2m\del^s\\
  &\leq
  2\gamma(\kappa)4^{\kappa t}+2(4^{-\kappa}\del^{-s})\del^s\leq
  2(\gamma(\kappa)4^{\kappa t}+4^{-\kappa}). \qedhere
\end{align*}
\end{proof}
\vspace{0pt}
\begin{lem}~\label{est2}
Let $p\in\ccset$ be such that $\kappa(p)=\abs{p}-1$.
Let $i>\abs{p}$ and $\del=\gamma(i)$. Then
\[
  C_\del(\cyl p)\cdot\del^s\leq 24\cdot 4^{-\abs p}.
\]
\end{lem}
\begin{proof}
Write $n=\abs p$.
Let $T=\{q\in2^i:p\subs q\}$ and $T_k=\{q\in T:\kappa(q)=k\}$.
It is obvious that $\cyl p=\bigcup_{q\in T}\cyl q$ and
$T=\bigcup_{k=n-1}^{i-1}T_k$.
Therefore
\[
  C_\del(\cyl p)\leq\sum_{k=n-1}^{i-1}\sum_{q\in T_k}C_\del(\cyl q).
\]
If $q\in T_k$, then all values of $q$ except those between
$n$ and $k-1$ are prescribed. Thus
$\abs{T_k}=2^{(k-1)-(n-1)}=2^{k-n}$ for $k\geq n$ and $\abs{T_{n-1}}=1$,
so $\abs{T_k}\leq2^{k-n+1}$ for all $k\in[n-1,m)$.
Using Lemma~\ref{est1} to estimate each $C_\del(\cyl q)\del^s$
we thus get
\begin{align*}
  C_\del(\cyl p)\del^s
  &\leq
  2\sum_{k=n-1}^{i-1}\abs{T_k}\bigl(4^{tk}\gamma(k)+4^{-k}\bigr)
  \leq
  2\sum_{k=n-1}^{i-1}2^{k-n+1}\bigl(4^{tk}\gamma(k)+4^{-k}\bigr)\\
  &\leq
  2^{-n+2}\sum_{k=n-1}^\infty 2^k\bigl(4^{tk}\gamma(k)+4^{-k}\bigr)\\
  &\leq
  2^{-n+2}\left(\sum_{k=n-1}^\infty2^{(1+2t)k}\gamma(k)+
  \sum_{k=n-1}^\infty2^{-k}\right).
\end{align*}
Use condition~\eqref{C3} to estimate $\sum2^{(1+2t)k}\gamma(k)$ and
sum up the geometric series to conclude that
\[
  C_\del(\cyl p)\del^s\leq
  2^{-n+2}(2^{-(n-1)}+4\cdot2^{-n})\leq 24\cdot4^{-n}. \qedhere
\]
\end{proof}
\begin{proof}[{\rm\textbf{Proof of Proposition~\ref{main1}}}]
$i,j,n,m$ denote natural numbers throughout the proof.
Put $\del_i=\gamma(i)$.
Let $A_j=\{x\in\CCset:x(j)=1\}$,
$\AAA_j=\{p\in\ccset:\abs p=j+1,p(j)=1\}$.
Since $\abs{\AAA_j}\leq2^j$ and
$A_j=\bigcup\{\cyl p:p\in\AAA_j\}$, Lemma~\ref{est2} yields,
for all $i>j+1$,
\begin{equation}\label{estAi}
  C_{\del_i}(A_j)\del_i^s\leq
  \sum_{p\in\AAA_j}C_{\del_i}(\cyl p)\del_i^s\leq
  2^j\cdot24\cdot4^{-j}=24\cdot2^{-j}.
\end{equation}
Consider the sets
\begin{equation}\label{Enm}
  E_{nm}=\bigcup\{A_j:n<j\leq m\},\quad E_n=\bigcup\{A_j:n<j\}.
\end{equation}
By~\eqref{estAi}
\begin{equation}\label{estMnm}
  C_{\del_i}(E_{nm})\del_i^s\leq 24\sum_{i=n+1}^m2^{-i}
  \leq 24\cdot2^{-n}
\end{equation}
holds for each $i>m$. Therefore $\lhs^{s}_0(E_{nm})\leq 24\cdot2^{-n}$ for
each $m>n$. Since the sequence $\seq{E_{nm}:m>n}$ forms
an increasing cover of $E_n$, we conclude that
$\dhs^{s}(E_n)\leq 24\cdot2^{-n}$ for all $n$.

Now consider the set $E=\bigcap_{n\in\Nset}E_n$. Obviously
$\dhs^{s}(E)\leq\inf_{n\in\Nset}\dhs^{s}(E_n)=0$. As $E$ consists of
all sequences $x\in\CCset$ that are not eventually zero,
it covers all $\xxx$ up to a countable set. Therefore $\dhs^{s}(\xxx)=0$.

Letting $j=0$ in~\eqref{estAi} yields $\lhs^{s}_0(\xxx)\leq24$: for
$\xxx=A_0$. We proved (i).

To prove (ii) suppose the contrary:
$U$ can be covered by countably many sets of finite $\lpack^{s}_0$.
We may suppose that these sets are relatively closed. Hence Baire Category Theorem
yields an open set $V\subs U$ with $\lpack^{s}_0(V)<\infty$, which
contradicts Proposition~\ref{xxx}.

To prove (iii) let $Q=\xxx\setminus E$ and let $K\subs E$ be compact. 
We already know that $Q$ is countable. 
Let $\eps>0$. We show that $\lhs_0^{s}(K)<\eps$. Choose $n\in\Nset$ such that 
$24\cdot2^{-n}<\eps$.
By the definition of $E$, the family $\{A_j:j>n\}$ is an open cover of $E$.
Since $K$ is compact, there is $m>n$ such that $K\subs E_{nm}$.
By \eqref{estMnm}, 
\[
  C_{\del_i}(K)\del_i^s\leq C_{\del_i}(E_{nm})\del_i^s\leq 24\cdot2^{-n}<\eps.
\]
Therefore $\lhs_0^{s}(K)\leq\displaystyle\liminf_{i\to\infty}C_{\del_i}(K)\del_i^s<\eps$.
(iii) is proved.
\end{proof}
We have enough to prove the main theorem on lower packing measures.
\begin{thm}\label{mainnn}
If $0<s<n$, then  $\lpack^s$ is neither semifinite nor inner regular on $\Rset^n$.
\end{thm}
\begin{proof}
We want to show that $\xxx^n$ is a witness. To begin with, note that 
\begin{equation}\label{prod}
  C_{2r}(X)\times C_{2r}(X)\leq C_{r}(X\times Y)\leq C_{r/2}(X)\cdot C_{r/2}(Y)
\end{equation}
holds for any $s>0$ and sets $X,Y$. Let $s'=s/n$.
\begin{claim}
If $E\subs\xxx$ is $G_\del$ dense, then $\lpack^{s}(E^n)=\infty$.
\end{claim}
\begin{cproof}
Assume the contrary.
Then $E^n$ can be covered by countably many sets of finite $\lpack^{s}_0$. 
We may assume each of them being closed. Since $E$ is $G_\del$ in a compact set, 
Baire category theorem applies: there is a closed set of finite $\lpack^{s}_0$ 
that contains an open rectangle $U_1\times\dots\times U_{n-1}\times U_n$.
Proposition~\ref{xxx} and~\eqref{prod} yield 
\[
  \lhs^{(n-1)s'}_0(U_1\times\dots\times U_{n-1})>0.
\]
By~\cite[Lemma~3.3]{MR3114775} and 
\[
  \lpack^{s}_0((U_1\times\dots\times U_{n-1})\times U_n)\geq
  \lhs^{(n-1)s'}_0(U_1\times\dots\times U_{n-1})\cdot\lpack^{s'}_0(U_n)=\infty, 
\]
a contradiction concluding the proof of the claim.
\end{cproof}
Proposition~\ref{main1} with~\eqref{prod} yield 
also $\dhs^{s}(\xxx^n)\leq(\dhs^{s'}(\xxx))^n=0$.
So Lemma~\ref{degen} with the Claim prove that $\lpack^s$ is a nontrivial degenerate
measure on $\xxx^n$, proving that $\lpack^s$ is not semifinite on $\Rset^n$.

It remains to show that $\lpack^s$ is not inner regular.
Consider the set $E=(\xxx\setminus Q)^n$. By the claim, $\lpack^s(E)=\infty$.
Let $K\subs E$ be compact. Consider the orthogonal projections $\pi(K)$ and let $L=\bigcup_{i=1}^n\pi_i(K)$. Then $L\subs\xxx\setminus Q$, so by Proposition~\ref{main1}(iii)
$\lhs_0^{s'}(L)=0$. Use~\eqref{prod} again to infer that $\lhs^s(L^n)=0$, and apply
Proposition~\ref{00} to get $\lpack^s(L^n)=0$. Since $K\subs L^n$,
we conclude that $\lpack^s(K)=0$, as required.
\end{proof}

\section{Hewitt-Stromberg measures are not semifinite}
\label{sec:LHS2}
In this section we finalize the picture by proving that $s$-dimensional 
Hewitt-Stromberg measures on $\Rset^n$ are not semifinite.
%
%
\begin{thm}\label{HSNS2}
If $0<s<n$, then $\lhs^s$ on $\Rset^n$ is not semifinite.
\end{thm}

Let $t>0$ and consider the set $\xxx$ constructed in the previous section.
While there $s$ was primary and $t=\frac1s-1$ secondary, here we will
start from a given $t>0$. 
Identify $\xxx$ with $\CCset$, as described before Lemma~\ref{diam}.
Fix also $s<\frac1{1+t}$.

For each $x\in\CCset$ and $n\in\Nset$ let 
\[
  \theta_x(n)=\inf(\spt x\setminus n)=\inf\{j\geq n:x(j)=1\}.
\]
Fix, once and for all, integers $a,b$ subject to $4\leq2a<b^{ts}$.

For each $n\in\Nset$ define
\[
  B_n=\{x\in\CCset:a^n\leq\theta_n(x)<b^n\}.
\]
\begin{lem}\label{LHS1}
Let $\mu$ be any finite Borel measure on $\xxx$. Then
$\displaystyle\liminf_{n\to\infty}\mu(B_n)=0$.
\end{lem}
\begin{proof}
Suppose first that 
\begin{equation}\label{cond1}
  i<j\leq a^i<b^i\leq a^j.
\end{equation}
We claim that under these conditions the sets $B_i$ and $B_j$ are disjoint.
Indeed, suppose that in contrast there is $x\in B_i\cap B_j$. 
Since $j\leq a^j$, we have $\theta_x(i)=\theta_x(j)$. 
At the same time $\theta_x(i)<b^i$ and $\theta_x(j)\geq a^j$,
which contradicts $b^n\leq a^m$.

Now, let $k\in\Nset$ be arbitrarily large and choose $n$ large enough subject to
\begin{equation}\label{cond2}
  b\leq a^n,\quad n^k\leq a^n
\end{equation}
and consider the sequence $n,n^2,\dots,n^k$. It is easy to verify that if $i<j$ are 
two numbers in this sequence, then \eqref{cond2} guaranty conditions \eqref{cond1}.
It follows that the family $B_{n},B_{n^2},\dots,B_{n^k}$ consists of mutually
disjoint sets. Since they are Borel, at least one them has measure $\mu$ at most
$\mu(\xxx)/k$. Since $k$ was arbitrary, we have 
$\displaystyle\liminf_{n\to\infty}\mu(B_n)=0$. 
\end{proof}
Fix $\del\in(0,1)$ such that $\del b^t>1$ and $2a\del^s<1$. The existence of such a $\del$
is guaranteed by the assumption $2a<b^{ts}$.
\begin{lem}\label{LHS2}
Let $\del_n=\del^n$. Then 
\begin{equation}\label{estB+-}
  \lim_{n\to\infty}C_{\del_n}(\xxx\setminus B_n)\cdot\del_n^s=0.
\end{equation}
\end{lem}
\begin{proof}
Let
\[
B_n^-=\{x\in\CCset:\theta_x(n)<a^n\}, \quad
B_n^+=\{x\in\CCset:\theta_x(n)\geq b^n\}.
\]
Clearly $B_n^-\cup B_n\cup B_n^+=\xxx$.
We first estimate $C_{\del_n}(B_n^-)$ and $C_{\del_n}(B_n^+)$.

For each $p\in2^n$ and $k\in[n,a^n)$ let $p_k\in2^{k+1}$ be defined as follows:
\[
  p_k(i)=
  \begin{cases}
    p(i) & \text{if } i<n,\\
    0    & \text{if } n\leq i<k,\\
    1    & \text{if } i=k.
  \end{cases}
\]
We estimate the diameters of the cones $\cyl{p_k}$: use Lemma~\ref{diam} and \eqref{C4}:
\[
  \diam\cyl{p_k}\leq\frac{2\gamma(k)}{(k+1)^t}
  \leq 2\gamma(0)\frac{q^n}{n!}.
\]
It follows that for $n$ large enough we have $\diam\cyl{p_k}<\del_n$.
The family $\{p_k:p\in2^n, k\in[n,a^n)\}$ covers $B_n^-$ and its size is $2^n(a^n-n)$.
Therefore
\begin{equation}\label{estB-}
  C_{\del_n}(B_n^-)\leq2^na^n.
\end{equation}

As to $B_n^+$,
for each $p\in2^n$ let $\bar{p}\in2^{b^n}$ be the continuation of $p$ by zeros, i.e.,
$\bar{p}(i)=p(i)$ if $i<n$ and $\bar{p}(i)=0$ if $i\geq n$.
Use Lemma~\ref{diam} to estimate the diameters of the cones $\cyl p$:
Since $\del b^t>1$, for $n$ large enough we have $\del_n>2\gamma(0)b^{-nt}$ and
therefore
\[
  \diam\cyl{\bar p}\leq\frac{2\gamma(\kappa(\bar p))}{\abs{\bar p}^t}
  \leq\frac{2\gamma(0)}{b^{nt}}<\del_n.
\]
The family $\{\bar p:p\in2^n\}$ covers $B_n^+$, so
\begin{equation}\label{estB+}
  C_{\del_n}(B_n^+)\leq2^n.
\end{equation}
Put together \eqref{estB-} and \eqref{estB+} and use the assumption $2a\del^s<1$ to get
\[
  C_{\del_n}(\xxx\setminus B_n)\cdot\del_n^s\leq
  2^n(1+a^n)\del^n
\]
and use the assumption $2a\del^s<1$ to get \eqref{estB+-}.
\end{proof}
\begin{lem}\label{HSNS3}
If $t>0$ and $s<\frac1{1+t}$, then $\lhs^s$ is degenerate on $\xxx$.
\end{lem}
\begin{proof}
We are using the notions and notation from the above lemmas.
Aiming towards contradiction, suppose that there is a Borel set $E\subs\xxx$
such that $0<\lhs^s(E)<\infty$. For $B\subs\xxx$ Borel let $\mu(B)=\lhs^s(B\cap E)$.
Thus defined $\mu$ is obviously a finite Borel measure on $\xxx$. 
By Lemma~\ref{LHS1}, $\displaystyle\liminf_{n\to\infty}\mu(B_n)=0$. Therefore there is 
an infinite set $I\subs\Nset$ such that $\sum_{n\in I}\mu(B_n)<\mu(E)$,
so letting $B=\bigcup_{n\in I}B_n$ we have $\mu(B)<\mu(E)$.
Let 
\[
  F=E\setminus B=\bigcap_{n\in I}(E\setminus B_n).
\]
Apply Lemma~\ref{LHS2}:
\[
  \mu(F)=\lhs^s(F)\leq\lhs_0^s(F)
  \leq\liminf_{n\in I}C_{\del_n}(\xxx\setminus B_n)\cdot\del_n^s=0.
\]
Since $E=F\cup B$, it follows that $\mu(E)=\mu(F)+\mu(B)=0$: a contradiction
concluding the proof.
\end{proof}

\begin{proof}[{\rm\textbf{Proof of Theorem~\ref{HSNS2}}}]
Let $s'=s/n$, choose $t>0$ such that $s'<\frac1{t+1}$ and consider the compact set $\xxx$.
Let $u=\frac{1}{t+1}$. We know from the proof of Theorem~\ref{mainnn} that 
$\lpack^u(\xxx)=\infty$.
Since $s'<u$, by~\cite[Proposition 2.12]{MR3114775} $\lhs^{s'}(\xxx)=\infty$.
By Lemma~\ref{HSNS3}, $\lhs^{s'}$ is degenerate on $\xxx$.
We now consider three mappings.
\begin{itemyze}
\item $T:\Cset\to[0,1]$ defined by $T(x)=\tfrac12\sum_{n\in\Nset} 2^{-n}x(n)$.
It is Lipschitz and, as proved in~\cite{invariants2},
$T^{-1}(E)$ is covered by three sets $E_0,E_1,E_2\subs\Cset$
such that $\diam E_i\leq\diam E$ for all $i=0,1,2$.
\item The $n$-th cartesian power $T_n:(\Cset)^n\to[0,1]^n$ of $T$ defined by 
$T_n((x_1,\dots,x_n)=(T(x_1),\dots,T(x_n))$.
\item $\xi:\Cset\to(\Cset)^n$ defined thus: $\xi(x)=(x_1,\dots,x_n)$,
where $x_k(i)=x(ni+k-1)$. There are constants $0<a<b$ such that
\[
  \forall x,y\in\Cset\quad ad(x,y)\leq (d(\xi(x),\xi(y)))^{1/n}\leq bd(x,y).
\]
\end{itemyze}
Let $\yyy=T_n(\xi(T^{-1}(\xxx)))$. Suppose that $0<\lhs^s(E)<\infty$ for some $E\subs\yyy$.
Let $\widehat{E}=T(\xi^{-1}(T_n^{-1}(E)))$. It is straightforward from the properties
of the three mappings that $0<\lhs^{s'}(\widehat E)<\infty$.
We arrived at a contradiction with Lemma~\ref{HSNS3}.
Since also $\lhs^s(\yyy)=\infty$, it follows that $\lhs^s$ 
is nontrivial and degenerate on $\yyy$.
\end{proof}

\bibliographystyle{amsplain}
\bibliography{semifin}

@article {MR1346667,
    AUTHOR = {Joyce, H. and Preiss, D.},
     TITLE = {On the existence of subsets of finite positive packing
              measure},
   JOURNAL = {Mathematika},
  FJOURNAL = {Mathematika. A Journal of Pure and Applied Mathematics},
    VOLUME = {42},
      YEAR = {1995},
    NUMBER = {1},
     PAGES = {15--24},
      ISSN = {0025-5793},
     CODEN = {MTKAAB},
   MRCLASS = {28A75},
  MRNUMBER = {1346667 (96g:28010)},
MRREVIEWER = {Lars Olsen},
       DOI = {10.1112/S002557930001130X},
       URL = {http://dx.doi.org/10.1112/S002557930001130X},
}

@article {MR1317515,
    AUTHOR = {Howroyd, J. D.},
     TITLE = {On dimension and on the existence of sets of finite positive
              {H}ausdorff measure},
   JOURNAL = {Proc. London Math. Soc. (3)},
  FJOURNAL = {Proceedings of the London Mathematical Society. Third Series},
    VOLUME = {70},
      YEAR = {1995},
    NUMBER = {3},
     PAGES = {581--604},
      ISSN = {0024-6115},
     CODEN = {PLMTAL},
   MRCLASS = {28A78},
  MRNUMBER = {1317515 (96b:28004)},
MRREVIEWER = {Hermann Haase},
       DOI = {10.1112/plms/s3-70.3.581},
       URL = {http://dx.doi.org/10.1112/plms/s3-70.3.581},
}

@book {MR0281862,
    AUTHOR = {Rogers, C. A.},
     TITLE = {Hausdorff measures},
 PUBLISHER = {Cambridge University Press},
   ADDRESS = {London},
      YEAR = {1970},
     PAGES = {viii+179},
   MRCLASS = {28.13},
  MRNUMBER = {0281862 (43 \#7576)},
MRREVIEWER = {Edwin Hewitt},
}

@article {MR3114775,
    AUTHOR = {Zindulka, Ond{\v{r}}ej},
     TITLE = {Packing measures and dimensions on {C}artesian products},
   JOURNAL = {Publ. Mat.},
  FJOURNAL = {Publicacions Matem\`atiques},
    VOLUME = {57},
      YEAR = {2013},
    NUMBER = {2},
     PAGES = {393--420},
      ISSN = {0214-1493},
   MRCLASS = {28A78 (54E45)},
  MRNUMBER = {3114775},
MRREVIEWER = {Enrique de Amo},
       DOI = {10.5565/PUBLMAT_57213_06},
       URL = {http://dx.doi.org/10.5565/PUBLMAT_57213_06},
}

@article {MR0053184,
    AUTHOR = {Davies, R. O.},
     TITLE = {Subsets of finite measure in analytic sets},
   JOURNAL = {Nederl. Akad. Wetensch. Proc. Ser. A. {\bf 55} = Indagationes
              Math.},
    VOLUME = {14},
      YEAR = {1952},
     PAGES = {488--489},
   MRCLASS = {27.2X},
  MRNUMBER = {0053184 (14,733g)},
MRREVIEWER = {H. D. Ursell},
}

@article {MR0048540,
    AUTHOR = {Besicovitch, A. S.},
     TITLE = {On existence of subsets of finite measure of sets of infinite
              measure},
   JOURNAL = {Nederl. Akad. Wetensch. Proc. Ser. A. {\bf 55} = Indagationes
              Math.},
    VOLUME = {14},
      YEAR = {1952},
     PAGES = {339--344},
   MRCLASS = {27.2X},
  MRNUMBER = {0048540 (14,28e)},
MRREVIEWER = {H. D. Ursell},
}

@article {MR2288081,
    AUTHOR = {Edgar, G. A.},
     TITLE = {Centered densities and fractal measures},
   JOURNAL = {New York J. Math.},
  FJOURNAL = {New York Journal of Mathematics},
    VOLUME = {13},
      YEAR = {2007},
     PAGES = {33--87 (electronic)},
      ISSN = {1076-9803},
   MRCLASS = {28A78 (28A12 28A80)},
  MRNUMBER = {2288081 (2008b:28006)},
MRREVIEWER = {Lars Olsen},
       URL = {http://nyjm.albany.edu:8000/j/2007/13_33.html},
}

@article {MR1844397,
    AUTHOR = {Edgar, G. A.},
     TITLE = {Packing measure in general metric space},
   JOURNAL = {Real Anal. Exchange},
  FJOURNAL = {Real Analysis Exchange},
    VOLUME = {26},
      YEAR = {2000/01},
    NUMBER = {2},
     PAGES = {831--852},
      ISSN = {0147-1937},
   MRCLASS = {28A78 (26A39 28A80)},
  MRNUMBER = {1844397 (2002e:28011)},
MRREVIEWER = {Claude Tricot},
}

@book {MR1484412,
    AUTHOR = {Edgar, Gerald A.},
     TITLE = {Integral, probability, and fractal measures},
 PUBLISHER = {Springer-Verlag},
   ADDRESS = {New York},
      YEAR = {1998},
     PAGES = {x+286},
      ISBN = {0-387-98205-1},
   MRCLASS = {28A80 (28A75 28A78 60D05)},
  MRNUMBER = {1484412 (99c:28024)},
MRREVIEWER = {Lars Olsen},
}

@article {MR918685,
    AUTHOR = {Haase, Hermann},
     TITLE = {Open-invariant measures and the covering number of sets},
   JOURNAL = {Math. Nachr.},
  FJOURNAL = {Mathematische Nachrichten},
    VOLUME = {134},
      YEAR = {1987},
     PAGES = {295--307},
      ISSN = {0025-584X},
     CODEN = {MTMNAQ},
   MRCLASS = {28C15},
  MRNUMBER = {918685 (89c:28016)},
MRREVIEWER = {B. Rodr{\'{\i}}guez-Salinas},
       DOI = {10.1002/mana.19871340121},
       URL = {http://dx.doi.org/10.1002/mana.19871340121},
}

@article {MR827889,
    AUTHOR = {Haase, Hermann},
     TITLE = {A contribution to measure and dimension of metric spaces},
   JOURNAL = {Math. Nachr.},
  FJOURNAL = {Mathematische Nachrichten},
    VOLUME = {124},
      YEAR = {1985},
     PAGES = {45--55},
      ISSN = {0025-584X},
     CODEN = {MTMNAQ},
   MRCLASS = {54F45 (54E35)},
  MRNUMBER = {827889 (87g:54079)},
MRREVIEWER = {O. Costinescu},
       DOI = {10.1002/mana.19851240104},
       URL = {http://dx.doi.org/10.1002/mana.19851240104},
}

@book {MR0188387,
    AUTHOR = {Hewitt, Edwin and Stromberg, Karl},
     TITLE = {Real and abstract analysis. {A} modern treatment of the theory
              of functions of a real variable},
 PUBLISHER = {Springer-Verlag},
   ADDRESS = {New York},
      YEAR = {1965},
     PAGES = {vii+476},
   MRCLASS = {28.00 (26.00)},
  MRNUMBER = {0188387 (32 \#5826)},
MRREVIEWER = {R. E. Edwards},
}

@article {MR1269937,
    AUTHOR = {Hu, Xiaoyu and Taylor, S. James},
     TITLE = {Fractal properties of products and projections of measures in
              {${\bf R}^d$}},
   JOURNAL = {Math. Proc. Cambridge Philos. Soc.},
  FJOURNAL = {Mathematical Proceedings of the Cambridge Philosophical
              Society},
    VOLUME = {115},
      YEAR = {1994},
    NUMBER = {3},
     PAGES = {527--544},
      ISSN = {0305-0041},
     CODEN = {MPCPCO},
   MRCLASS = {28A80},
  MRNUMBER = {1269937 (95f:28013)},
MRREVIEWER = {Claude Tricot},
       DOI = {10.1017/S0305004100072285},
       URL = {http://dx.doi.org/10.1017/S0305004100072285},
}

@article {MR1295987,
    AUTHOR = {Solecki, S{\l}awomir},
     TITLE = {Covering analytic sets by families of closed sets},
   JOURNAL = {J. Symbolic Logic},
  FJOURNAL = {The Journal of Symbolic Logic},
    VOLUME = {59},
      YEAR = {1994},
    NUMBER = {3},
     PAGES = {1022--1031},
      ISSN = {0022-4812,1943-5886},
   MRCLASS = {54H05 (03E15 04A15)},
  MRNUMBER = {1295987},
MRREVIEWER = {Edward\ Azoff},
       DOI = {10.2307/2275926},
       URL = {https://doi.org/10.2307/2275926},
}

@article {MR240267,
    AUTHOR = {Davies, Roy O. and Rogers, C. A.},
     TITLE = {The problem of subsets of finite positive measure},
   JOURNAL = {Bull. London Math. Soc.},
  FJOURNAL = {The Bulletin of the London Mathematical Society},
    VOLUME = {1},
      YEAR = {1969},
     PAGES = {47--54},
      ISSN = {0024-6093,1469-2120},
   MRCLASS = {28.10},
  MRNUMBER = {240267},
MRREVIEWER = {D.\ G.\ Larman},
       DOI = {10.1112/blms/1.1.47},
       URL = {https://doi.org/10.1112/blms/1.1.47},
}

@Article{MR2957686,
  author     = {Zindulka, Ond{\v{r}}ej},
  journal    = {Fund. Math.},
  title      = {Universal measure zero, large {H}ausdorff dimension, and nearly {L}ipschitz maps},
  year       = {2012},
  issn       = {0016-2736},
  note       = {to appear},
  number     = {2},
  pages      = {95--119},
  volume     = {218},
  doi        = {10.4064/fm218-2-1},
  fjournal   = {Fundamenta Mathematicae},
  mrclass    = {28A78 (54E35 54F45)},
  mrnumber   = {2957686},
  mrreviewer = {Matthew Badger},
  url        = {http://dx.doi.org/10.4064/fm218-2-1},
}

@article {MR3831258,
    AUTHOR = {Jurina, S. and MacGregor, N. and Mitchell, A. and Olsen, L.
              and Stylianou, A.},
     TITLE = {On the {H}ausdorff and packing measures of typical compact
              metric spaces},
   JOURNAL = {Aequationes Math.},
  FJOURNAL = {Aequationes Mathematicae},
    VOLUME = {92},
      YEAR = {2018},
    NUMBER = {4},
     PAGES = {709--735},
      ISSN = {0001-9054,1420-8903},
   MRCLASS = {28A78 (28A80)},
  MRNUMBER = {3831258},
MRREVIEWER = {J\"org\ Neunh\"auserer},
       DOI = {10.1007/s00010-018-0548-5},
       URL = {https://doi.org/10.1007/s00010-018-0548-5},
}

@article {MR4563067,
    AUTHOR = {Attia, Najmeddine and Guizani, Omrane and Mahjoub, Amal},
     TITLE = {Some relations between {H}ewitt-{S}tromberg premeasure and
              {H}ewitt-{S}tromberg measure},
   JOURNAL = {Filomat},
  FJOURNAL = {Univerzitet u Ni\v su. Prirodno-Matemati\v cki Fakultet.
              Filomat},
    VOLUME = {37},
      YEAR = {2023},
    NUMBER = {1},
     PAGES = {13--20},
      ISSN = {0354-5180,2406-0933},
   MRCLASS = {28A78 (28A80)},
  MRNUMBER = {4563067},
       DOI = {10.1007/s10231-022-01248-0},
       URL = {https://doi.org/10.1007/s10231-022-01248-0},
}

@unpublished{invariants2,
    author = {M. Hru\v{s}\'{a}k and Zindulka, O. },
    title = {Fractal measures and special subsets of reals},
    note = {to appear}
}

@article {MR4128263,
    AUTHOR = {Selmi, Bilel},
     TITLE = {A note on the multifractal {H}ewitt-{S}tromberg measures in a
              probability space},
   JOURNAL = {Korean J. Math.},
  FJOURNAL = {The Korean Journal of Mathematics},
    VOLUME = {28},
      YEAR = {2020},
    NUMBER = {2},
     PAGES = {323--341},
      ISSN = {1976-8605,2288-1433},
   MRCLASS = {28A78 (28A80)},
  MRNUMBER = {4128263},
       DOI = {10.11568/kjm.2020.28.2.323},
       URL = {https://doi.org/10.11568/kjm.2020.28.2.323},
}

@article {MR4445921,
    AUTHOR = {Douzi, Zied and Selmi, Bilel},
     TITLE = {Projection theorems for {H}ewitt-{S}tromberg and modified
              intermediate dimensions},
   JOURNAL = {Results Math.},
  FJOURNAL = {Results in Mathematics},
    VOLUME = {77},
      YEAR = {2022},
    NUMBER = {4},
     PAGES = {Paper No. 158, 14},
      ISSN = {1422-6383,1420-9012},
   MRCLASS = {28A20 (28A75 28A78 28A80 49Q15)},
  MRNUMBER = {4445921},
MRREVIEWER = {Alex\ Rutar},
       DOI = {10.1007/s00025-022-01685-6},
       URL = {https://doi.org/10.1007/s00025-022-01685-6},
}

@article {MR4349456,
    AUTHOR = {Selmi, Bilel},
     TITLE = {A review on multifractal analysis of {H}ewitt-{S}tromberg
              measures},
   JOURNAL = {J. Geom. Anal.},
  FJOURNAL = {Journal of Geometric Analysis},
    VOLUME = {32},
      YEAR = {2022},
    NUMBER = {1},
     PAGES = {Paper No. 12, 44},
      ISSN = {1050-6926,1559-002X},
   MRCLASS = {28A78 (28A80)},
  MRNUMBER = {4349456},
       DOI = {10.1007/s12220-021-00753-7},
       URL = {https://doi.org/10.1007/s12220-021-00753-7},
}
\end{document}